\documentclass[12pt,reqno]{amsart}

\usepackage[margin=1in]{geometry}
\usepackage{amsmath,amsthm,amssymb,amscd}
\usepackage{microtype}
\usepackage{enumitem}
\usepackage{hyperref}

\usepackage{tikz}
\usetikzlibrary{angles,calc,arrows.meta}

\newtheorem{thm}{Theorem}

\newtheorem{cor}[thm]{Corollary}
\newtheorem{lem}[thm]{Lemma}
\newtheorem{clm}[thm]{Claim}

\theoremstyle{definition}

\newtheorem{rem}[thm]{Remark}
\newtheorem{ex}[thm]{Example}

\newtheorem{ass}[thm]{Assumption}

\theoremstyle{remark}
\newtheorem*{org}{Organization}
\newtheorem*{ack}{Acknowledgments}
\newtheorem*{ai}{AI statement}

\numberwithin{thm}{section}
\numberwithin{equation}{section}

\setlist[enumerate]{label=(\arabic*),font=\upshape}

\newcommand{\step}[1]{\medskip\noindent\textit{#1.}}

\newcommand{\R}{\mathbb{R}}
\newcommand{\Z}{\mathbb{Z}}
\newcommand{\Sbb}{\mathbb{S}}

\DeclareMathOperator{\dist}{dist}
\DeclareMathOperator{\diam}{diam}

\title[Infinitesimal topological regularity]{Infinitesimal topological regularity of\\Alexandrov spaces}
\author[T. Fujioka]{Tadashi Fujioka}
\address{Department of Applied Mathematics, Fukuoka University, Fukuoka 814-0180, Japan}
\email{tfujioka@fukuoka-u.ac.jp, tfujioka210@gmail.com}
\date{\today}

\begin{document}

\begin{abstract}
We prove that every iterated space of directions of an Alexandrov space without proper extremal subsets is homeomorphic to a sphere. We also show the same result for each extremal stratum of an Alexandrov space. These results extend the topological regularity theorem of Perelman--Petrunin for extremal strata to all infinitesimal levels.
\end{abstract}

\maketitle

\section{Introduction}\label{sec:intro}

\subsection{Main results}\label{sec:main}

The main result of this paper confirms a conjecture formulated in the author's previous work \cite[Conjecture 1.3]{F:cs}.

\begin{thm}\label{thm:main}
Let $X$ be an Alexandrov space without proper extremal subsets.
Then every iterated space of directions of $X$ is homeomorphic to a sphere.
\end{thm}

A complete finite-dimensional geodesic space $X$ is called an \emph{Alexandrov space} if it has a lower curvature bound in the sense of triangle comparison (\cite{BGP}).
For $p\in X$, the \emph{space of directions} $\Sigma_pX$ of $X$ at $p$ is the completion of the space of geodesic directions emanating from $p$ equipped with the angle metric.
It is a basic fact that $\Sigma_pX$ is a compact Alexandrov space of curvature $\ge1$.
This allows us to take a space of directions of a space of directions, and so on.
More precisely, we say that $\Sigma$ is a \textit{$k$-th iterated space of directions} of $X$ at $p$ if there exists a sequence $p=\xi_1,\dots,\xi_k$ such that
\[
\Sigma=\Sigma_{\xi_k}\cdots\Sigma_{\xi_1}X,\qquad \xi_i\in\Sigma_{\xi_{i-1}}\cdots\Sigma_{\xi_1}X
\]
for $2\le i\le k$.
We also write
\[\Sigma=\Sigma^kX\text{ or }\Sigma_p^kX\]
without specifying the sequence $\xi_1,\xi_2,\dots,\xi_k$.

A closed subset $E$ of an Alexandrov space $X$ is called \emph{extremal} if the following condition holds (\cite{PP:ext}):
\begin{itemize}
\item[($*$)] for any $q\in X\setminus E$, whenever the distance function $d(q,\cdot)$ restricted to $E$ attains a local minimum at $p\in E$, the point $p$ is a critical point of $d(q,\cdot)$.
\end{itemize}
Here, being a critical point means that every direction at $p$ makes an angle $\le\pi/2$ with some direction of a shortest path from $p$ to $q$.
Roughly speaking, this means that the space of normal directions to $E$ at each point has diameter at most $\pi/2$.
Typical examples of extremal subsets are the boundary of an Alexandrov space and the fixed point set in a quotient Alexandrov space.
We say that $X$ \emph{has no proper extremal subsets} if its only extremal subsets are $\emptyset$ and $X$.

Perelman--Petrunin \cite{PP:ext}, who introduced the notion of an extremal subset, proved that if an Alexandrov space $X$ contains no proper extremal subsets, then $X$ is a topological manifold (more generally, the set of nonmanifold points in $X$ is extremal).
In other words, if there are no such \emph{geometric} singular sets, then the space is \emph{topologically} regular.
Theorem \ref{thm:main} extends their result to all infinitesimal levels.

The following example, based on the double suspension theorem in geometric topology, motivates Theorem \ref{thm:main}.
It illustrates how nonspherical iterated spaces of directions can occur in an Alexandrov topological manifold in the presence of a proper extremal subset.

\begin{ex}\label{ex:main}
For an Alexandrov space $\Sigma$ with curvature $\ge1$, we denote by $S(\Sigma)$ the \textit{spherical suspension} over $\Sigma$, which is again an Alexandrov space with curvature $\ge1$ (\cite{BGP}).
Iterating this procedure, we define the \textit{$k$-fold spherical suspension} over $\Sigma$ by
\[
S^k(\Sigma)=\underbrace{S(S(\cdots S}_k(\Sigma)\cdots)).
\]
Alternatively, $S^k(\Sigma)$ is the spherical join of $\Sbb^{k-1}$ and $\Sigma$.

Suppose that $\Sigma$ is the Poincar\'e homology sphere with constant curvature $1$.
In particular, we have $\diam\Sigma\le\pi/2$ (cf.\ \cite{GS}).
Set
\[X=S^{k+1}(\Sigma),\quad k\ge1.\]
Then the isometrically embedded $\Sbb^k\subset X$ is an extremal subset because of the diameter condition.
Moreover, for any $x\in\Sbb^k$, the spaces $S(\Sigma)$ and $\Sigma$ occur as a $k$-th and a $(k+1)$-th iterated space of directions at $x$, respectively.
Neither of them is homeomorphic to a sphere.
On the other hand, $X$ itself is a topological sphere by the double suspension theorem of Cannon \cite{Ca} and Edwards \cite{E:icm,E:susp}.
\end{ex}

The above example suggests that, for each $k$, the set of points with a nonspherical $k$-th iterated space of directions forms an extremal subset of an Alexandrov topological manifold (or, more generally, an Alexandrov homology manifold).
We verify this idea in the following theorem, from which Theorem \ref{thm:main} immediately follows.

\begin{thm}\label{thm:main'}
Let $X$ be an Alexandrov homology $n$-manifold.
For any $k\ge1$, let $E_k(X)$ be the set of points at which some $k$-th iterated space of directions is not homeomorphic to a sphere, i.e.,
\[E_k(X)=\{p\in X\mid\exists\Sigma_p^kX\ncong S^{n-k}\}.\]
Then $E_k(X)$ is an extremal subset of $X$.
If nonempty, its local dimension at each point is either $k$ or $k-1$.
\end{thm}

Note that $E_k(X)$ is empty for $k\ge n-2$, since every iterated space of directions has the homology of a sphere and is a topological manifold in dimensions at most two (see Section \ref{sec:prehom}).
Thus the nontrivial range of Theorem \ref{thm:main'} is $1\le k\le n-3$.

\begin{rem}\label{rem:dim}
Combining Theorem \ref{thm:main'} with the recent work of Alattar--Tadman \cite{AT}, we can determine the local dimension of $E_k$ more precisely.
Indeed, their result implies that
\[
E_k(X)=E_{k-1}(X)\quad\text{if $n-k$ is odd},
\]
where $E_0(X)$ denotes the set of nonmanifold points of $X$.
See Lemma \ref{lem:parity} for the proof.
Consequently, if $E_k(X)$ is nonempty, its local dimension is everywhere $k$ or $k-1$, according as $n-k$ is even or odd.
\end{rem}

As a corollary, we obtain the following sphere theorem for iterated spaces of directions.
This gives a sufficient condition for ruling out nonspherical iterated spaces of directions arising from spherical suspensions over a homology sphere, as in Example \ref{ex:main}.

\begin{cor}\label{cor:main}
Let $\Sigma$ be an Alexandrov homology manifold with curvature $\ge1$.
Suppose that $\Sigma$ contains $k+3$ points with pairwise distances $>\pi/2$, where $k\ge1$.
Then every $k$-th iterated space of directions of $\Sigma$ is homeomorphic to a sphere.
\end{cor}

The conclusion also holds for $k=0$, in the sense that $\Sigma$ itself is homeomorphic to a sphere (see \cite[Remark 4.10]{F:cs}).
The assumption of Corollary \ref{cor:main} is optimal both in the number of points and in the strict inequality for their pairwise distances.
Indeed, the embedded sphere $\Sbb^k\subset X$ in Example \ref{ex:main} contains $k+2$ points with pairwise distances $>\pi/2$ (the vertices of a regular simplex) and $2k+2$ points with pairwise distances $\ge\pi/2$ (the positive and negative coordinate directions).

The assumption of Theorem \ref{thm:main} that there are no proper extremal subsets may seem strong.
However, it simply means that $X$ coincides with its top extremal stratum, in the sense described below.
Theorem \ref{thm:main} can be generalized to each extremal stratum of an arbitrary Alexandrov space.

\begin{thm}\label{thm:ext}
Let $X$ be an Alexandrov space and $F$ a primitive extremal subset of $X$ (possibly $F=X$).
Let $\mathring F$ denote the main part of $F$.
Then for any $p\in\mathring F$, every iterated space of directions of $F$ at $p$ is homeomorphic to a sphere.
\end{thm}

A \emph{primitive extremal subset} is an extremal subset that cannot be represented as a union of two proper extremal subsets.
The \emph{main part} of a primitive extremal subset is obtained by removing all its proper extremal subsets.
Perelman--Petrunin \cite{PP:ext} proved that the main parts of primitive extremal subsets are topological manifolds and form a disjoint covering of an Alexandrov space.
This is called the \emph{extremal stratification}.
Theorem \ref{thm:ext} thus establishes infinitesimal topological regularity of these strata in their horizontal directions.

As mentioned at the beginning, the present paper is a continuation of the author's previous work \cite{F:cs}, in which Theorem \ref{thm:main} was conjectured.
The cases $k=1$ of Theorem \ref{thm:main'} and Corollary \ref{cor:main} were proved in \cite[Theorem 4.1, Remark 4.4, and Corollary 4.6]{F:cs}.
Both results were also proved for polyhedral Alexandrov spaces in \cite[Theorem 5.2 and Corollary 5.5]{F:cs}.
The proof of Theorem \ref{thm:main'} follows essentially the same strategy as in the polyhedral case, as we will see below.

\subsection{Idea of the proof}\label{sec:idea}

We explain the idea of the proof of Theorem \ref{thm:main'}.
We work in a more general setting of extremal subsets, which also enables us to prove Theorem \ref{thm:ext}.

For an extremal subset $F$ of an Alexandrov space $X$ and $p\in F$, the space of directions $\Sigma_pF$ of $F$ at $p$ is an extremal subset of $\Sigma_pX$.
This allows us to define iterated spaces of directions of $F$ in the same way as for $X$.
We say that $F$ is an \emph{extremal homology manifold} if it is topologically a homology manifold.
In this case, $\Sigma_pF$ is again an extremal homology manifold (see Section \ref{sec:prehom}).

We prove the following generalization of Theorem \ref{thm:main'}.

\begin{thm}\label{thm:mainrel}
Let $F$ be an extremal homology manifold in an Alexandrov space $X$.
For any $k\ge1$, let $E_k(F)$ be the set of points of $F$ at which some $k$-th iterated space of directions of $F$ is not homeomorphic to a sphere.
Then $E_k(F)$ is an extremal subset of $X$.
If nonempty, its local dimension at each point is either $k$ or $k-1$.
\end{thm}

We prove this theorem by induction on $k$.
To carry out the induction, we prove simultaneously the following stability theorem for the sets $E_k$.
Whenever we consider a sequence of Alexandrov spaces, we assume a uniform lower curvature bound.

\begin{thm}\label{thm:stabconv}
Let $X_j$ be a sequence of $n$-dimensional Alexandrov spaces converging to an $n$-dimensional Alexandrov space $X$ in the (pointed) Gromov--Hausdorff sense.
Let $F_j$ be a sequence of extremal homology manifolds of $X_j$ converging to an extremal homology manifold $F$ of $X$.
Then for any $k\ge1$, we have
\[
E_k(F_j)\longrightarrow E_k(F)
\]
under the convergence of the ambient spaces.
\end{thm}

The key observation in the proof of Theorem \ref{thm:mainrel} is the following equality:
\begin{equation}\label{eq:main}
\Sigma_pE_k(F)=E_{k-1}(\Sigma_pF)
\end{equation}
for any $p\in F$, where $E_0$ denotes the set of nonmanifold points.
The corresponding equality was established in the polyhedral case in the author's previous work (\cite[Claim 5.3]{F:cs}).
As observed there (\cite[Remark 5.6]{F:cs}), once this equality is established, the extremality of $E_k(F)$ follows from that of $E_{k-1}(\Sigma_pF)$, using the infinitesimal characterization of extremal subsets (Lemma \ref{lem:ext}).

The proof of \eqref{eq:main} in the polyhedral case relies on the local cone structure, which allows us to identify a small metric sphere centered at $p$ with $\Sigma_pX$ after rescaling.
In the general case, we seek a substitute for such spheres that approximates $\Sigma_pX$ and to which the induction hypothesis applies.
To this end, we use Kapovitch's idea in his proof of the regularity theorem for smoothable Alexandrov spaces (\cite{K:reg}; see the next subsection).
We construct convex hypersurfaces $H$ around $p$ as level sets of strictly concave functions, so that, after rescaling, $H$ and $F\cap H$ approximate $\Sigma_pX$ and $\Sigma_pF$, respectively.
We show that $F\cap H$ is an extremal subset of the corresponding convex superlevel set $H^+$.
This explains why the relative setting is natural even if we start with $F=X$ (however, see also Remark \ref{rem:boundary} concerning the boundary conjecture).

Using these convex sections, we first establish the equality
\begin{equation}\label{eq:section}
E_k(F)\cap H=E_{k-1}(F\cap H).
\end{equation}
We then obtain \eqref{eq:main} by taking a blow-up limit at $p$.
Each step of the induction thus proceeds as follows:
\[
\begin{gathered}
\underset{\text{(Induction hypothesis)}}{\text{Theorems \ref{thm:mainrel} and \ref{thm:stabconv} }(l<k)}
\\[1.5ex]
\Longrightarrow
\underset{\text{(Convex sections)}}{\text{Equality \eqref{eq:section}}}
\Longrightarrow
\underset{\text{(Spaces of directions)}}{\text{Equality \eqref{eq:main}}}
\\[1.5ex]
\Longrightarrow
\underset{\text{(Extremality)}}{\text{Theorem \ref{thm:mainrel} }(k)}
\Longrightarrow
\underset{\text{(Stability)}}{\text{Theorem \ref{thm:stabconv} }(k)}
\end{gathered}
\]
Let us explain these steps in more detail.
The base case $k=0$ follows from Kapovitch's relative stability theorem \cite{K:stab} (Theorem \ref{thm:relstab}).

We first describe a key geometric property of the convex sections $H$ used throughout the induction argument.
In the polyhedral case, the crucial observation is that, when $H$ is a small metric sphere centered at $p$, the space of directions $\Sigma_qF$ at any $q\in F\cap H$ is the spherical suspension of $\Sigma_q(F\cap H)$.
This relation need not hold for our convex sections.
Nevertheless, we recover it in the limit as $H$ shrinks to $p$.
More precisely, for points $q\in F\cap H$, we have, after passing to a subsequence,
\[
\Sigma_qF\longrightarrow S(\Lambda'),
\qquad
\Sigma_q(F\cap H)\longrightarrow\Lambda'
\]
as $H\to p$, where $\Lambda'$ is an extremal homology manifold in an Alexandrov space with curvature $\ge1$.
Figure \ref{fig:section} illustrates this situation in the case $F=X$.
The suspension corresponds to the splitting off of the radial direction in the limit of the tangent cones $T_qF$.
This suspension relation in the limit is the key to extending the argument in the polyhedral case to general Alexandrov spaces.

\begin{figure}[ht]
\centering
\begin{tikzpicture}[line cap=round,line join=round, every node/.style={font=\normalsize,inner sep=2pt}]
  \def\R{2.3}
  \def\r{0.58}
  \def\s{1.25}
  \def\D{6.35}
  \coordinate (p) at (0,0);
  \coordinate (q) at (\R,0);
  \pgfmathsetmacro{\xx}{\R-\r*\r/(2*\R)}
  \pgfmathsetmacro{\yy}{sqrt(\R*\R-\xx*\xx)}
  \coordinate (a) at (\xx,\yy);
  \coordinate (b) at (\xx,-\yy);
  \coordinate (L) at ($(q)+(-\r,0)$);
  \coordinate (U) at ($(q)+(\r,0)$);
  \draw[thin,dashed,gray] (p)--(U);
  \draw[semithick] (p) circle[radius=\R cm];
  \foreach \ang in {120,240}{
    \draw[->,thin,>=stealth] (\ang:\R)--(\ang:{0.58*\R});
  }
  \coordinate (limitcenter) at (\D,0);
  \foreach \ang in {65,-65}{
    \draw[gray,thin,densely dotted] ($(q)+(\ang:\r)$)--($(limitcenter)+({180-\ang}:\s)$);
  }
  \coordinate (arrowcenter) at ($(U)!0.5!($(limitcenter)+(-\s,0)$)$);
  \draw[->,semithick,>=stealth] ($(arrowcenter)+(-0.43,0)$)--($(arrowcenter)+(0.43,0)$);
  \draw[semithick,densely dashed] (q) circle[radius=\r cm];
  \fill (p) circle[radius=1.35pt] node[below]{$p$};
  \fill (q) circle[radius=1.35pt] node[below right,inner sep=1pt]{$q$};
  \foreach \pt in {a,b}{\fill (\pt) circle[radius=1.75pt];}
  \foreach \pt in {L,U}{\draw[semithick,fill=white] (\pt) circle[radius=1.65pt];}
  \node[above left] at (138:\R) {$H$};
  \node[above] at ($(q)+(0.18,\r+0.27)$) {$\Sigma_qF$};
  \draw[thin] (b)--($(q)+(0.17,-1.25)$)--++(0.22,0) node[right] {$\Sigma_q(F\cap H)$};
  \begin{scope}[xshift=\D cm]
    \coordinate (c) at (0,0);
    \coordinate (a') at (0,\s);
    \coordinate (b') at (0,-\s);
    \coordinate (L') at (-\s,0);
    \coordinate (U') at (\s,0);
    \draw[thin,dashed,gray] (L')--(U');
    \draw[semithick] (c) circle[radius=\s cm];
    \foreach \pt in {a',b'}{\fill (\pt) circle[radius=1.75pt];}
    \foreach \pt in {L',U'}{\draw[semithick,fill=white] (\pt) circle[radius=1.65pt];}
    \node[above right] at (45:\s) {$S(\Lambda')$};
    \node[below=3pt] at (b') {$\Lambda'$};
  \end{scope}
\end{tikzpicture}
\caption{}
\label{fig:section}
\end{figure}

We now explain the induction step.
To establish \eqref{eq:section}, we need to show that $q\in E_k(F)$ if and only if $q\in E_{k-1}(F\cap H)$.
Using the stability theorem (Theorem \ref{thm:stabconv}) for smaller values of $k$, we reduce this equivalence to a comparison of the iterated spaces of directions of $S(\Lambda')$ and $\Lambda'$.
The suspension relation allows us to apply essentially the same topological argument as in the polyhedral case (Lemma \ref{lem:susp}), based on Wu's topological regularity theorem \cite{W:alex,W:ed}.
This gives \eqref{eq:section}.

We next establish \eqref{eq:main} and then prove the extremality theorem (Theorem \ref{thm:mainrel}) for $k$.
After rescaling, the sections $F\cap H$ converge to $\Sigma_pF$ as $H$ shrinks to $p$.
Applying the stability theorem for $k-1$ to this convergence, we obtain \eqref{eq:main} as the limit of \eqref{eq:section}.
By \eqref{eq:main} and the extremality of $E_{k-1}(\Sigma_pF)$ given by the induction hypothesis, the spaces of directions of $E_k(F)$ are extremal in the corresponding spaces of directions of $X$.
Using the infinitesimal characterization of extremal subsets due to Perelman--Petrunin \cite{PP:ext} (Lemma \ref{lem:ext}), we obtain Theorem \ref{thm:mainrel} for $k$.

Finally, we prove the stability theorem (Theorem \ref{thm:stabconv}) for $k$.
Using convex sections and \eqref{eq:section}, we reduce the desired convergence to that of the singular sets of order $k-1$, to which the induction hypothesis applies.
Here we also use the extremality of $E_k(F_j)$ just established.
This completes the proof of Theorem \ref{thm:stabconv} for $k$ and hence the induction.

To summarize, our proof is essentially a combination of Kapovitch's method of convex sections for smoothable Alexandrov spaces \cite{K:reg} with the argument developed in the polyhedral case in the author's previous work \cite{F:cs}.

The lifting part of Theorem \ref{thm:stabconv} can in fact be generalized to arbitrary iterated spaces of directions of extremal subsets.
Using the same method of convex sections, we prove the following relative and iterated version of Kapovitch's stability theorem for spaces of directions (\cite[Theorem 5.1]{K:reg}; cf.\ \cite{MY:stab,MY:err}).
The iterated version was already suggested in \cite[Remark 5.4]{K:reg}.
We prove this result in Appendix \ref{sec:stab}.

\begin{thm}\label{thm:stab}
Let $(X_j,p_j)$ be a sequence of $n$-dimensional Alexandrov spaces converging to an $n$-dimensional Alexandrov space $(X,p)$ in the pointed Gromov--Hausdorff sense.
Let $F_j$ be a sequence of extremal subsets of $X_j$ converging to an extremal subset $F$ of $X$.
Let $\Sigma_p^kF$ be a $k$-th iterated space of directions of $F$ at $p\in F$.
Then there exist $\hat p_j\in F_j$ converging to $p$ and $k$-th iterated spaces of directions $\Sigma_{\hat p_j}^kF_j$ of $F_j$ at $\hat p_j$ such that
\[
\Sigma_{\hat p_j}^kF_j\cong\Sigma_p^kF
\]
for all sufficiently large $j$.
\end{thm}

\subsection{Related results}\label{sec:related}

In addition to the results of Perelman--Petrunin \cite{PP:ext} and the author's previous work \cite{F:cs} discussed above, here we collect several related results from the literature.
We discuss the most recent work of Lebedeva \cite{L:stab} separately in the next subsection.

\subsubsection*{Wu's regularity theorem}

Wu \cite{W:alex,W:ed} showed that an Alexandrov space is a topological manifold if and only if every space of directions is a homology manifold with the homotopy type of a sphere; see Section \ref{sec:prehom}.
However, this characterization is not enough to rule out topological singularities at infinitesimal levels, as in Example \ref{ex:main}.

\subsubsection*{Kapovitch's regularity theorem}

The conclusion of Theorem \ref{thm:main} also holds for any \emph{smoothable} Alexandrov space, i.e., any noncollapsing limit of Riemannian manifolds with sectional curvature bounded below.
This was proved by Kapovitch \cite{K:reg} (cf.\ \cite[Chapter 3, Problem 32]{Peter}).
A smoothable Alexandrov space, however, may have proper extremal subsets that arise from the concentration of curvature.
Conversely, an Alexandrov space without proper extremal subsets need not be smoothable if the recent result of Galaz-Garc\'ia--Qian--Tadman--Tuschmann \cite[Theorem A]{GQTT:stab} holds.
Indeed, their result implies the existence of an exotic $7$-sphere with sectional curvature $\ge 1$ and diameter $>\pi/2$.
The spherical suspension of such a sphere has no proper extremal subsets but is not smoothable (\cite[Remark 1.10]{K:reg}).

\subsubsection*{Radius sphere theorem}

The radius sphere theorem, proved independently by Grove--Petersen \cite{GP:rad} and Perelman--Petrunin \cite{PP:qg,Pet:app}, states that if an Alexandrov space $\Sigma$ of curvature $\ge1$ has radius $>\pi/2$, then $\Sigma$ is homeomorphic to a sphere.
Perelman--Petrunin actually showed that every iterated space of directions of $\Sigma$ has radius $>\pi/2$, and hence they are all homeomorphic to spheres.
It is known that if $\Sigma$ has radius $>\pi/2$, then $\Sigma$ has no proper extremal subsets (\cite[Proposition 1.4.1]{PP:ext}).
Therefore, Theorem \ref{thm:main} gives yet another proof of the radius sphere theorem for iterated spaces of directions.

\subsubsection*{Packing radius theorems}

Regarding Corollary \ref{cor:main}, Grove--Wilhelm \cite[Theorem C]{GW:rad} proved that if an Alexandrov space $\Sigma$ of curvature $\ge1$ contains $k+1$ points with pairwise distances $>\pi/2$, then $\Sigma$ is homeomorphic to a $k$-fold spherical suspension.
In the maximal case, $k=\dim\Sigma+1$, $\Sigma$ is bi-Lipschitz homeomorphic to the standard sphere (cf.\ \cite{Per:alex,Per:mor}, \cite[proof of Corollary 1.9]{F:nc}).
In the Riemannian case, Grove--Wilhelm \cite{GW:exo} further obtained restrictions on the differentiable structure of $\Sigma$ in terms of the number of such $\pi/2$-discrete points.

\subsubsection*{Alattar--Tadman's work}

Recently, Alattar--Tadman \cite[Theorems C and D]{AT} proved that every odd-dimensional Alexandrov homology manifold is a topological manifold and that every space of directions of an even-dimensional Alexandrov topological manifold is homeomorphic to a sphere.
The latter result does not require the absence of proper extremal subsets and therefore gives a partial improvement of the non-iterated version of Theorem \ref{thm:main}.
Their proof is based on Petrunin's Synge theorem \cite[Theorem 2.1]{Pet:para}.

\subsubsection*{Collapsing theory}

Historically, the study of Alexandrov spaces has been motivated by the collapsing theory of Riemannian manifolds under a lower curvature bound.
Perelman \cite{Per:col} studied collapsing over Alexandrov spaces without proper extremal subsets.
The author \cite{F:good,F:eu} slightly improved Perelman's result and discussed the general case with extremal subsets.
See also related conjectures by Alesker \cite{A:conj}.

\subsubsection*{Lytchak--Nagano's theory}

Lytchak--Nagano \cite{LN:geo,LN:top} developed the structure theory of geodesically complete spaces with curvature bounded above, which has many parallels to the theory of Alexandrov spaces.
They obtained analogs of Wu's regularity theorem, Kapovitch's regularity theorem, and the radius sphere theorem; see \cite[Theorems 1.1, 1.3, 1.5]{LN:top}.
The author \cite{F:nc, F:ext} introduced the notion of extremal subsets in such spaces and studied their relationship with local topological regularity.
It would be interesting to study their relationship with infinitesimal topological regularity as well.

\subsection{Further regularity}\label{sec:problem}

While the author was preparing this paper, Nina Lebedeva posted a preprint \cite{L:stab} claiming a proof of Perelman's bi-Lipschitz stability conjecture (see also \cite{Al}).
In particular, she gives alternative proofs of Theorems \ref{thm:main} and \ref{thm:main'} and Corollary \ref{cor:main} using the Lipschitz theory developed there (see \cite[Sections 12 and 13]{L:stab}).

In fact, under the assumption of Theorem \ref{thm:main}, Lebedeva obtains a stronger conclusion: $X$ is a \emph{Lipschitz manifold}, i.e., locally bi-Lipschitz homeomorphic to Euclidean space.
Her argument is based on a Lipschitz version of Perelman's fibration theorem, which implies that every closed subset invariant under local bi-Lipschitz homeomorphisms is extremal \cite[Corollary 3]{L:stab}.
Since local bi-Lipschitz equivalence to Euclidean space is preserved under taking tangent cones, the conclusion of Theorem \ref{thm:main} follows from this Lipschitz regularity by adapting the argument of Siebenmann--Sullivan \cite[Theorem 1]{SS}.

The same observation also provides a new interpretation of Kapovitch's regularity theorem discussed in the previous subsection.
Indeed, the bi-Lipschitz stability theorem implies that any smoothable Alexandrov space is a Lipschitz manifold, and hence the above argument applies.
Thus, although the class of Alexandrov spaces without proper extremal subsets differs from that of smoothable Alexandrov spaces, both regularity theorems can be understood in terms of the Lipschitz manifold structure of the underlying spaces.
Our proof, on the other hand, establishes infinitesimal topological regularity (including the relative version) directly, without relying on the Lipschitz versions of the stability and fibration theorems.

It remains an interesting question whether Alexandrov spaces without proper extremal subsets admit a PL structure that in some sense reflects their metric geometry (cf.\ \cite[Remark 1.5]{F:cs} for the polyhedral case).
Note that even the existence of a triangulation is not known in general.
Another notion of regularity for Alexandrov spaces is given by the DC structure introduced by Perelman \cite{Per:dc}.
In this connection, see \cite[Question 1.3]{K:stab} and \cite{Z:dc}.

\begin{org}
In Section \ref{sec:pre}, we recall basic facts on extremal subsets and extremal homology manifolds.
In Section \ref{sec:convex}, we study convex sections of Alexandrov spaces and extremal subsets.
In Section \ref{sec:prf}, we prove the main results (Theorems \ref{thm:main}, \ref{thm:main'}, \ref{thm:ext}, \ref{thm:mainrel}, \ref{thm:stabconv} and Corollary \ref{cor:main}).
Finally, in Appendix \ref{sec:stab}, we prove the infinitesimal stability theorem (Theorem \ref{thm:stab}).
\end{org}

\begin{ack}
The author would like to thank Mohammad Alattar, Shijie Gu, and Nina Lebedeva for helpful discussions.
This work was supported by JSPS KAKENHI 25K23336.
\end{ack}

\begin{ai}
This paper is based on an unpublished manuscript prepared by the author in October 2026 without the use of AI.
The proof of the main result in that manuscript contained a gap.
Through subsequent discussions with ChatGPT (GPT-6.2, OpenAI), the author found that this gap could be filled by incorporating the stability of the singular sets (Theorem \ref{thm:stabconv}), previously discussed as a consequence of the regularity theorem, into the induction argument.
ChatGPT was also used to facilitate the preparation of the present manuscript.
The author worked out both the mathematical content and the exposition of the paper and takes full responsibility for it.
\end{ai}

\section{Preliminaries}\label{sec:pre}

We refer to \cite[Section 2]{F:cs} and references therein for the basics of Alexandrov spaces and extremal subsets.
Here, after fixing notation and conventions, we recall several facts on extremal subsets and extremal homology manifolds.
In particular, we discuss the topological regularity of extremal homology manifolds based on Wu’s results \cite{W:alex,W:ed} and study the behavior of their singular sets under spherical suspensions.

\subsection{Notation and conventions}

The distance between $x$ and $y$ is denoted by $d(x,y)$.
The distance function $d(p,\cdot)$ from $p$ is denoted by $\dist_p$.
The open and closed balls around $p$ of radius $r$ and the corresponding metric sphere are denoted by $B(p,r)$, $\bar B(p,r)$, and $\partial B(p,r)$, respectively.

Let $X$ be an Alexandrov space; unless otherwise stated, the lower curvature bound is $-1$.
We denote by $T_pX$ and $\Sigma_pX$ the tangent cone and the space of directions of $X$ at $p$, respectively.
Recall that $T_pX$ is the Euclidean cone over $\Sigma_pX$, which will be denoted by $C(\Sigma_pX)$.
The vertex of the cone will be denoted by $o$.
Alternatively, $(T_pX,o)$ is defined as a Gromov--Hausdorff blow-up
\[
\lim_{\lambda\to\infty}(\lambda X,p),
\]
where $\lambda X$ denotes the space $X$ with metric $\lambda d$.
For distinct points $p,q\in X$, we denote by $q'_p\in\Sigma_pX$ a direction of a shortest path from $p$ to $q$.

We follow \cite{Pet:sc} for the definitions of concave, strictly concave, and semiconcave functions on Alexandrov spaces.
In particular, if the space has boundary, these conditions are imposed on the natural extension of the function to its double.

\subsection{Extremal subsets}\label{sec:preext}

We recall several basic facts on extremal subsets.
We begin with the definitions of spaces of directions and tangent cones for arbitrary subsets of Alexandrov spaces.

Let $X$ be an Alexandrov space.
For a subset $F\subset X$ (not necessarily closed) and $p\in\bar F$, we define the \emph{space of directions} $\Sigma_pF$ of $F$ at $p$ to be the set of directions $\xi\in\Sigma_pX$ such that there exists a sequence $p_i\in F\setminus\{p\}$ satisfying
\[
p_i\to p,\qquad (p_i)'_p\to\xi.
\]
The \emph{tangent cone} $T_pF$ of $F$ at $p$ is defined as the Euclidean cone over $\Sigma_pF$.
Recall that if $F$ is extremal, then $\Sigma_pF$ and $T_pF$ are extremal subsets of $\Sigma_pX$ and $T_pX$, respectively.
Moreover, $T_pF$ is the limit of $\lambda F$ under the convergence $(\lambda X,p)\to(T_pX,o)$ as $\lambda\to\infty$.

The \emph{dimension} of an extremal subset $F$ is defined as its Hausdorff dimension, which coincides with its topological dimension.
The same holds for any relatively open subset of $F$.
The local dimension of $F$ at $p\in F$ is defined as
\[
\lim_{r\to0}\dim(F\cap B(p,r))
\]
and coincides with $\dim T_pF$.
See \cite[Section 3]{F:reg} for more details.

An equivalent definition of an extremal subset is given in terms of gradient flows (\cite[Section 4]{Pet:sc}): a subset $F$ of $X$ is extremal if and only if it is invariant under the gradient flow of any semiconcave function.

We will use the following infinitesimal characterization of extremal subsets due to Perelman--Petrunin \cite[Proposition 1.4]{PP:ext}.

\begin{lem}\label{lem:ext}
Let $X$ be an Alexandrov space and $F$ a closed subset of $X$.
Then $F$ is extremal in $X$ if and only if $\Sigma_pF$ is extremal in $\Sigma_pX$ for any $p\in F$ and satisfies the following additional conditions:
\begin{enumerate}
\item If $\Sigma_pF=\emptyset$, then $\diam\Sigma_pX\le\pi/2$.
\item If $\Sigma_pF=\{\xi\}$, then $\Sigma_pX=\bar B(\xi,\pi/2)$.
\end{enumerate}
\end{lem}

We will also frequently use the following relative version of Perelman's stability theorem due to Kapovitch \cite[Theorem 9.2]{K:stab}.
Recall that limits of extremal subsets under Gromov–Hausdorff convergence are again extremal.

\begin{thm}\label{thm:relstab}
Let $(X_j,F_j)$ be a noncollapsing sequence of compact Alexandrov spaces with extremal subsets converging to $(X,F)$.
Then, for all sufficiently large $j$, there exist homeomorphisms of pairs
\[
(X,F)\cong(X_j,F_j)
\]
that are $\varepsilon_j$-close to the given Gromov--Hausdorff approximations, where $\varepsilon_j\to0$.
\end{thm}

\subsection{Extremal homology manifolds}\label{sec:prehom}

A \emph{homology $n$-manifold} is a topological space $Y$ whose local integral homology is isomorphic to that of the $n$-dimensional Euclidean space, i.e.,
\[
H_*(Y,Y\setminus\{y\};\Z)\cong H_*(\R^n,\R^n\setminus\{0\};\Z)
\]
for any $y\in Y$.
An extremal subset that is a homology manifold is called an \emph{extremal homology manifold}.
An extremal homology manifold with the homology of a sphere is called an \emph{extremal homology sphere}; we do not assume it is a topological manifold.

By the Perelman--Petrunin theory \cite{PP:ext} (cf.\ \cite[Remark 9.5]{K:stab}), any extremal homology manifold is an MCS space in the sense of Perelman \cite{Per:alex,Per:mor}.
Furthermore, it is a cone-like space in the terminology of Wu \cite{W:ed}, and hence we can apply Wu's results on cone-like spaces to extremal homology manifolds.

Let $F$ be an extremal homology manifold in an Alexandrov space $X$ and $p\in F$.
We have the following properties:
\begin{enumerate}
\item $\Sigma_pF$ is an extremal homology sphere in $\Sigma_pX$.\label{item:1}
\item The set of nonmanifold points in $F$ is discrete, and each is an extremal point of $X$.\label{item:2}
\item If $\dim F\le3$, then $F$ is a topological manifold and $\Sigma_pF$ is a topological sphere.\label{item:3}
\item If $\dim F\ge4$, $p$ is a manifold point of $F$ if and only if $\Sigma_pF$ is simply connected.\label{item:4}
\end{enumerate}
Property \ref{item:1} follows from the relative version of Perelman's conical neighborhood theorem (see \cite[Section 9]{K:stab}) and \cite[Proposition 2.1]{W:ed}.
The discreteness in Property \ref{item:2} follows from \cite[Theorem 2.4]{W:ed} applied to $\Sigma_pF$, while the extremality follows from the Perelman--Petrunin theory \cite{PP:ext}.
Properties \ref{item:3} and \ref{item:4} follow from \cite[Proposition 2.2 and Theorem 1.4]{W:ed}, respectively.

We will also frequently use the following fact:
\begin{enumerate}[start=5]
\item A simply connected closed topological manifold with the homology of a sphere is homeomorphic to a sphere.\label{item:5}
\end{enumerate}
Property \ref{item:5} follows from Whitehead's theorem and the generalized Poincar\'e conjecture.

\subsection{Singular sets and spherical suspensions}\label{sec:presusp}

By Property \ref{item:1}, the class of extremal homology manifolds is closed under taking spaces of directions. In particular, every iterated space of directions of an extremal homology manifold is an extremal homology sphere.

Recall that for an extremal homology manifold $F$, we denote by $E_k(F)$ the set of points at which some $k$-th iterated space of directions of $F$ is not homeomorphic to a sphere ($k\ge1$), and by $E_0(F)$ the set of nonmanifold points of $F$.
By definition, for any $k\ge2$, we have
\[
p\in E_k(F)\iff E_{k-1}(\Sigma_pF)\ne\emptyset.
\]
For $k=1$, the situation is slightly different: there are two possible obstructions to $\Sigma_p F$ being a sphere, namely, the existence of nonmanifold points and the failure of simple connectivity (Property \ref{item:5}).
By Property \ref{item:4}, the latter is equivalent to $p\in E_0(F)$ if $\dim F\ge 4$.
Thus we have
\begin{equation}\label{eq:E1}
p\in E_1(F)\iff p\in E_0(F)\text{ or }E_0(\Sigma_p F)\ne\emptyset.
\end{equation}
This equivalence also holds in lower dimensions by Property \ref{item:3}.

Next we discuss the properties of spherical suspensions over extremal homology spheres.
Let $\Sigma'$ be an extremal homology sphere in an Alexandrov space $\Sigma$ with curvature $\ge1$.
Then $S(\Sigma')$ is an extremal homology sphere in $S(\Sigma)$.
By Property \ref{item:2}, any point of $S(\Sigma')$ other than the poles is a manifold point (otherwise, the nonmanifold points would not be isolated).
Henceforth, assume that $\dim\Sigma'\ge 3$.
By Property \ref{item:4}, $S(\Sigma')$ is a topological manifold if and only if $\Sigma'$ is simply connected.
Since $S(\Sigma')$ itself is simply connected, by Property \ref{item:5} we obtain
\[
S(\Sigma')\text{ is a topological sphere}\iff \Sigma'\text{ is simply connected}.
\]
Combining this with Property \ref{item:4}, we see that for any extremal homology manifold $F$ with $\dim F\ge 4$ and $p\in F$,
\begin{equation}\label{eq:susp}
p\notin E_0(F)\iff S(\Sigma_pF)\text{ is a topological sphere}.
\end{equation}
This equivalence also holds in lower dimensions by Property \ref{item:3}.

We now generalize the observation in the proof of \cite[Claim 5.3]{F:cs} for the polyhedral case.

\begin{lem}\label{lem:susp}
Let $\Sigma'$ be an extremal homology sphere in an Alexandrov space $\Sigma$ with curvature $\ge1$.
Then $E_1(S(\Sigma'))=\emptyset$ if and only if $\Sigma'$ is homeomorphic to a sphere.
Moreover, for any $k\ge2$, we have
\[
E_k(S(\Sigma'))=\emptyset\iff E_{k-1}(\Sigma')=\emptyset.
\]
\end{lem}

Note that the two cases in the statement express the same assertion if we regard $\Sigma'$ itself as its zeroth iterated space of directions.

\begin{proof}
By Property \ref{item:3}, we may assume $\dim\Sigma'-k+1\ge3$.
The space of directions of $S(\Sigma')$ at a pole is isometric to $\Sigma'$, while the space of directions at any other point is isometric to $S(\Sigma_x\Sigma')$ for some $x\in\Sigma'$.
Therefore, for a $k$-th iterated space of directions of $S(\Sigma')$, we have the following two possibilities:
\[
\Sigma^kS(\Sigma')=
\begin{cases}
\Sigma^{k-1}\Sigma',\\
S(\Sigma^k\Sigma').
\end{cases}
\]
The ``only if'' part of the lemma follows by considering the former case.

To prove the ``if'' part, suppose that every $\Sigma^{k-1}\Sigma'$ is a topological sphere.
In particular, it is a topological manifold.
By \eqref{eq:susp}, the spherical suspension of any space of directions of $\Sigma^{k-1}\Sigma'$ is a topological sphere.
Thus, in either case, $\Sigma^kS(\Sigma')$ is a topological sphere.
\end{proof}

Finally, we prove the equality in Remark \ref{rem:dim}, although we will not use it in the rest of the paper.

\begin{lem}\label{lem:parity}
Let $X$ be an $n$-dimensional Alexandrov homology manifold.
If $n-k$ is odd, where $k\ge1$, then
\[
E_k(X)=E_{k-1}(X).
\]
\end{lem}

\begin{proof}
By Property \ref{item:3}, we may assume $n-k\ge3$.
By Alattar--Tadman \cite[Theorem C]{AT} and Property \ref{item:4}, every odd-dimensional iterated space of directions is a topological manifold and every even-dimensional one of dimension at least four is simply connected.
Since $n-k$ is odd, it follows from Properties \ref{item:4} and \ref{item:5} that both $p\in E_k(X)$ and $p\in E_{k-1}(X)$ are equivalent to the existence of a $k$-th iterated space of directions at $p$ that is not simply connected.
\end{proof}

\section{Convex sections}\label{sec:convex}

In this section, we develop the geometric tools needed in the proof of the main theorems.
We construct convex sections of Alexandrov spaces and study their relationship with extremal subsets as well as their behavior under rescaling and Gromov–Hausdorff convergence.

We first recall the construction of strictly concave functions due to Perelman \cite{Per:mor} and Perelman--Petrunin \cite{PP:ext}, following the exposition of Kapovitch \cite[Section 4]{K:reg}.
The additional point here is that such functions can be chosen to approximate the negative distance function from the vertex of a Euclidean cone.

\begin{lem}\label{lem:conc}
Let $(X_j,o_j)$ be a sequence of Alexandrov spaces with curvature $\ge-\varepsilon_j$, where $\varepsilon_j\to0$, converging without collapse to a Euclidean cone $(C(\Sigma),o)$.
Then, for all sufficiently large $j$, there exist strictly concave functions $h_j$ on $B(o_j,10)$ such that
\[
h_j\longrightarrow-\dist_o,\qquad
\limsup_{j\to\infty}\operatorname{Lip}h_j\le1,
\]
where $\operatorname{Lip}h_j$ denotes the Lipschitz constant of $h_j$.
\end{lem}

\begin{proof}
Fix $0<\delta'\ll\delta\ll1$.
Take a maximal $\delta$-separated net $\{\eta_\alpha\}_{\alpha=1}^{N}$ in $\Sigma$ and a maximal $\delta'$-separated net $\{\eta_{\alpha\beta}\}_{\beta=1}^{N_\alpha}$ in each $B(\eta_\alpha,\delta)\subset\Sigma$.

For sufficiently large $R>0$, set $q_{\alpha\beta}=R\eta_{\alpha\beta}\in C(\Sigma)$ and take $q_{\alpha\beta,j}\in X_j$ converging to $q_{\alpha\beta}$.
We construct a function of the form
\[
h_{R,j}(x)=R\min_\alpha\frac1{N_\alpha}
\sum_\beta\phi\left(\frac{d(x,q_{\alpha\beta,j})}{R}\right),
\]
where $\phi$ is a smooth, strictly concave increasing function defined near $1$ with $\phi(1)=0$, $\phi'(1)=1$, and $\phi''(1)$ sufficiently negative.

By the same argument as in the proof of \cite[Lemma 4.2]{K:reg}, the function $h_{R,j}$ is strictly concave on $B(o_j,10)$ for sufficiently large $R$ and $j$.
The same argument applies on the double when $X_j$ has boundary, since at each point the distances to the points $q_{\alpha\beta,j}$ can all be realized by their lifts in the same copy of $X_j$.

For sufficiently large $R$ and $j$, the values of $d(x,q_{\alpha\beta,j})/R$ on $B(o_j,10)$ are uniformly close to $1$.
Since $\phi'(1)=1$ and distance functions are $1$-Lipschitz, we obtain
\[
\limsup_{R,j\to\infty}\operatorname{Lip}h_{R,j}\le1,
\]
where we first let $j\to\infty$ and then $R\to\infty$.

Finally, as $j\to\infty$, the functions $h_{R,j}$ converge to the function
\[
h_R(x)=R\min_\alpha\frac{1}{N_\alpha}
\sum_\beta
\phi\left(\frac{d(x,q_{\alpha\beta})}{R}\right).
\]
Since $\phi(1)=0$ and $\phi'(1)=1$, we have $R\phi\left(1+s/R\right)\to s$ as $R\to\infty$, uniformly for bounded $s$.
On the other hand, by the definition of the cone metric on $C(\Sigma)$, for $r\ge0$ and $\xi,\eta\in\Sigma$, we have $d(r\xi,R\eta)-R\to-r\cos d(\xi,\eta)$.
Combining these two limits, we obtain
\[
\lim_{R\to\infty}h_R(r\xi)
=-r\max_\alpha\frac{1}{N_\alpha}
\sum_\beta\cos d(\xi,\eta_{\alpha\beta}).
\]
By the choice of the nets, for any $\xi\in\Sigma$, there exists $\alpha$ such that $d(\xi,\eta_{\alpha\beta})\le 2\delta$ for all $\beta$.
Hence
\[
-r\le\lim_{R\to\infty}h_R(r\xi)\le-r\cos2\delta.
\]
Choosing $\delta\to0$ and $R\to\infty$ by a diagonal argument as $j\to\infty$, we obtain the desired sequence of functions $h_j$.
\end{proof}

We now use the functions constructed in Lemma \ref{lem:conc} to obtain convex sections of Alexandrov spaces and their extremal subsets and study their convergence at two different scales.

\begin{lem}\label{lem:convex}
Let $(X_j,F_j,o_j)\to(C(\Sigma),C(\Sigma'),o)$
be a noncollapsing convergence of Alexandrov spaces with extremal subsets, where $X_j$ has curvature $\ge-\varepsilon_j$ with $\varepsilon_j\to0$.
Let $h_j$ be as in Lemma \ref{lem:conc} and take a sequence $c_j\to-1$.
Set
\[
H_j=\{h_j=c_j\},\qquad
H_j^+=\{h_j\ge c_j\},\qquad
H_j'=F_j\cap H_j.
\]
Then, for all sufficiently large $j$, $H_j^+$ is a compact convex subset of $X_j$, and $H_j$ and $H_j'$ are extremal subsets of $H_j^+$.
Furthermore, the following hold:
\begin{enumerate}
\item We have
\[
(H_j^+,H_j')\longrightarrow
\bigl(\bar B_{C(\Sigma)}(o,1),\Sigma'\bigr).
\]
\item For any sequence $p_j\in H_j'$, after passing to a subsequence, we have
\[
\begin{aligned}
(T_{p_j}X_j,T_{p_j}F_j)
&\longrightarrow
(\mathbb R\times C(\Lambda),\mathbb R\times C(\Lambda')),\\
(T_{p_j}H_j^+,T_{p_j}H_j')
&\longrightarrow
(\mathbb R_+\times C(\Lambda),\{0\}\times C(\Lambda'))
\end{aligned}
\]
for some Alexandrov space $\Lambda$ with curvature $\ge1$ and an extremal subset $\Lambda'$ of $\Lambda$.
\end{enumerate}
\end{lem}

Figure \ref{fig:convex-sections} illustrates the two convergences in the case $F_j=X_j$, so that we omit the primes.
While (1) describes the convergence of the convex sections themselves, (2) describes the convergence after taking tangent cones at points on the sections. In the latter convergence, the radial direction of $C(\Sigma)$ gives rise to a line factor, and the tangent cones of the sections converge to a slice perpendicular to this factor.

\begin{figure}[ht]
\centering
\begin{tikzpicture}[line cap=round,line join=round,every node/.style={font=\normalsize,inner sep=2pt},
  boundary/.style={semithick},guide/.style={thin,dashed,gray},
  conv/.style={->,>=stealth,semithick}]
  \def\figrad{1.55}
  \def\figoffset{0.29}
  \def\colsep{7.0}
  \def\rowsep{4.95}
  \def\tangrad{1.78}
  \pgfmathsetmacro{\arcrad}{sqrt(\figrad*\figrad+\figoffset*\figoffset)}
  \pgfmathsetmacro{\tiltangle}{atan2(\figoffset,\figrad)}
  \coordinate (oj) at (0,0);
  \coordinate (pj) at (\figrad,0);
  \fill[gray!14] (pj) arc[start angle=\tiltangle,end angle={180-\tiltangle},radius=\arcrad cm]
    arc[start angle={180+\tiltangle},end angle={360-\tiltangle},radius=\arcrad cm] -- cycle;
  \draw[boundary] (pj) arc[start angle=\tiltangle,end angle={180-\tiltangle},radius=\arcrad cm]
    arc[start angle={180+\tiltangle},end angle={360-\tiltangle},radius=\arcrad cm];
  \draw[guide] (oj)--(pj);
  \fill (oj) circle[radius=1.35pt] node[below] {$o_j$};
  \fill (pj) circle[radius=1.35pt] node[above right] {$p_j$};
  \node at (-.48,.5) {$H_j^+$};
  \coordinate (hmark) at ($(0,-\figoffset)+(125:\arcrad)$);
  \node[above left] at (hmark) {$H_j$};
  \node[above] at (0,1.75) {$X_j$};
  \begin{scope}[xshift=\colsep cm]
    \coordinate (o) at (0,0);
    \coordinate (xi) at (\figrad,0);
    \fill[gray!14] (o) circle[radius=\figrad cm];
    \draw[boundary] (o) circle[radius=\figrad cm];
    \draw[guide] (o)--(xi);
    \fill (o) circle[radius=1.35pt] node[below] {$o$};
    \fill (xi) circle[radius=1.35pt] node[above right] {$\xi$};
    \node at (-.05,.58) {$\bar B_{C(\Sigma)}(o,1)$};
    \node[above left] at (125:\figrad) {$\Sigma$};
    \node[above] at (0,1.75) {$C(\Sigma)$};
  \end{scope}
  \draw[conv] (2.35,0)--(4.65,0) node[midway,above] {$j\to\infty$};
  \draw[conv] (pj) ++(.02,-.27)--(.75,-2.35)
     node[midway,right,align=left,font=\small] {blow-up};
  \begin{scope}[yshift=-\rowsep cm]
    \coordinate (v) at (0,0);
    \pgfmathsetmacro{\upperray}{90+\tiltangle}
    \pgfmathsetmacro{\lowerray}{270-\tiltangle}
    \fill[gray!14] (v)--(\upperray:\tangrad) arc[start angle=\upperray,end angle=\lowerray,radius=\tangrad cm]--cycle;
    \draw[guide] (v) circle[radius=\tangrad cm];
    \draw[boundary] (\upperray:\tangrad)--(v)--(\lowerray:\tangrad);
    \draw[guide] (-\tangrad,0)--(\tangrad,0);
    \fill (v) circle[radius=1.35pt];
    \node[above] at (0,{\tangrad+.15}) {$T_{p_j}X_j$};
    \node at (-.87,.42) {$T_{p_j}H_j^+$};
    \node[below right] at (\lowerray:\tangrad) {$T_{p_j}H_j$};
  \end{scope}
  \begin{scope}[xshift=\colsep cm,yshift=-\rowsep cm]
    \coordinate (vlim) at (0,0);
    \fill[gray!14] (vlim)--(90:\tangrad) arc[start angle=90,end angle=270,radius=\tangrad cm]--cycle;
    \draw[guide] (vlim) circle[radius=\tangrad cm];
    \draw[boundary] (0,\tangrad)--(0,-\tangrad);
    \draw[guide] (-\tangrad,0)--(\tangrad,0);
    \fill (vlim) circle[radius=1.35pt];
    \node[above] at (0,{\tangrad+.15}) {$\mathbb R\times C(\Lambda)$};
    \node[align=center,font=\small] at (-.83,.60) {$\mathbb R_+\times$\\$C(\Lambda)$};
    \node[below right] at (0,-\tangrad) {$\{0\}\times C(\Lambda)$};
  \end{scope}
  \draw[conv] (2.35,-\rowsep)--(4.65,-\rowsep) node[midway,above] {$j\to\infty$};
\end{tikzpicture}
\caption{}
\label{fig:convex-sections}
\end{figure}

\begin{proof}
Since $h_j\to-\dist_o$ and $c_j\to-1$, we have $H_j^+\subset B(o_j,2)$ for sufficiently large $j$.
Hence $H_j^+$ is compact and convex by the concavity of $h_j$ on $B(o_j,10)$.

If $X_j$ has no boundary, then $H_j=\partial H_j^+$ and hence $H_j$ is extremal in $H_j^+$.
In the case with boundary, we consider the corresponding superlevel set in the double of $X_j$ and use the fact that the image of an extremal subset under a submetry is extremal (\cite[Section 4.1]{Pet:sc}).

We next show that $F_j\cap H_j^+$ is extremal in $H_j^+$.
Suppose that for some $q\in H_j^+\setminus F_j$, the function $\dist_q$ attains a local minimum on $F_j\cap H_j^+$ at $p$.
By the extremality of $F_j$ in $X_j$, it suffices to consider the case $p\in F_j\cap H_j$.
The strict concavity of $h_j$ then implies
\[
d_ph_j(q'_p)>0.
\]
Hence the gradient flow of $h_j$, which preserves both $F_j$ and $H_j^+$, decreases the distance from $q$ at $p$.
Thus $p$ cannot be a local minimum of $\dist_q$ on $F_j\cap H_j^+$.
It follows that $F_j\cap H_j^+$ is extremal in $H_j^+$, and so is its intersection $H_j'$ with $H_j$.

We now prove (1).
By the convergence of $h_j$, $H_j^+$ converges to $\bar B_{C(\Sigma)}(o,1)$, and any limit point of $H_j'$ belongs to $\Sigma'$.
To prove the converse inclusion, note that by concavity and the convergence of $h_j$, the norm of its gradient is bounded away from zero near $H_j$.
Thus, by moving points of $F_j$ approaching $\Sigma'$ from the side $h_j<c_j$ along the gradient flow of $h_j$, we obtain the convergence of $H_j'$ to $\Sigma'$.

To prove (2), assume, after passing to a subsequence, that $p_j\to\xi\in\Sigma'$.
The directions at $p_j$ toward $o_j$ and toward points converging to $2\xi$ are almost antipodal.
Thus any limit of $T_{p_j}X_j$ splits off a line.
Moreover, extremal subsets in a metric product with $\mathbb R$ are invariant under translations along the line factor.
Hence, after passing to a subsequence, we obtain the first convergence in (2).

Take $\rho_j\to0$ sufficiently fast so that the rescalings of $X_j,F_j,H_j^+$, and $H_j'$ by the factor $\rho_j^{-1}$ at $p_j$ approximate their respective tangent cones.
In particular, by the first convergence in (2), we have
\[
(\rho_j^{-1}X_j,\rho_j^{-1}F_j,p_j)
\longrightarrow
(\mathbb R\times C(\Lambda),
\mathbb R\times C(\Lambda'),o).
\]
Consider the rescaled functions
\[
\tilde h_j=\frac{h_j-h_j(p_j)}{\rho_j}.
\]
By concavity, the slope of $\tilde h_j$ toward $o_j$ is bounded below by
\[
\frac{h_j(o_j)-h_j(p_j)}{d(o_j,p_j)}
\longrightarrow1.
\]
Together with $\limsup_{j\to\infty}\operatorname{Lip}h_j\le1$, this implies that the limit of $\tilde h_j$ is a concave $1$-Lipschitz function with slope $1$ along the inward ray of the line factor.
Comparing it with the Busemann functions associated with the two rays of the line, as in the proof of the splitting theorem, we see that it is precisely the projection onto the line factor, oriented toward $o_j$.

Now the second convergence in (2) follows by considering the superlevel sets of $\tilde h_j$ and their zero level sets in the rescaled extremal subsets, as in the proof of (1).
\end{proof}

\begin{rem}\label{rem:boundary}
Recall that the \emph{boundary conjecture} asserts that the boundary of an Alexandrov space, equipped with its intrinsic metric, is again an Alexandrov space with the same lower curvature bound (\cite[Section 13.4]{BGP}).
If this conjecture holds, the convex sections $H_j$ in Lemma \ref{lem:convex} are themselves Alexandrov spaces.
This, together with Petrunin's convergence theorem for the intrinsic metrics of extremal subsets (\cite[Theorem 1.2]{Pet:app}), would allow us to carry out the induction argument in the next section in the absolute setting alone.
Recently, Lebedeva posted a preprint \cite{L:bd} claiming a proof of the boundary conjecture.
Our approach, however, does not rely on this conjecture.
\end{rem}

\section{Proof of the main results}\label{sec:prf}

We prove Theorems \ref{thm:mainrel} and \ref{thm:stabconv} simultaneously by induction on $k$, allowing arbitrary dimensions of both the Alexandrov space and its extremal homology manifold.

The case $k=0$ follows from Property \ref{item:2} and Kapovitch's relative stability theorem (Theorem \ref{thm:relstab}).
For the induction step, fix $k\ge1$ and make the following assumption.

\begin{ass}\label{ass:ind}
For every integer $0\le l<k$, the following hold:
\begin{enumerate}[label=(\arabic*)]
\item For any extremal homology manifold $F$ in an Alexandrov space $X$, $E_l(F)$ is an extremal subset of $X$ whose local dimension at each point is either $l-1$ or $l$.
\item For any noncollapsing convergence $(X_j,F_j)\to(X,F)$ of Alexandrov spaces with extremal homology manifolds, we have
\[
E_l(F_j)\longrightarrow E_l(F).
\]
\end{enumerate}
\end{ass}

We first establish the equality \eqref{eq:section}, using Lemma \ref{lem:susp} and Assumption \ref{ass:ind}(2).
We also deduce from this equality a convergence result for the singular sets on the convex sections, which will be used later.

\begin{clm}\label{clm:convex}
In the setting of Lemma \ref{lem:convex}, suppose in addition that $F_j$ and $\Sigma'$ are homology manifolds.
Then, for sufficiently large $j$, $H_j'$ is a homology manifold and we have
\[
E_k(F_j)\cap H_j=E_{k-1}(H_j').
\]
As a consequence,
\[
E_k(F_j)\cap H_j\longrightarrow E_{k-1}(\Sigma').
\]
\end{clm}

\begin{proof}
By Lemma \ref{lem:convex}(1) and the relative stability theorem, $H_j'$ is homeomorphic to $\Sigma'$ for sufficiently large $j$.

Suppose that the desired equality fails for infinitely many $j$ and take $p_j$ in the symmetric difference of the two sides.
By Lemma \ref{lem:convex}(2), after passing to a subsequence, we have
\[
\Sigma_{p_j}F_j\longrightarrow S(\Lambda'),
\qquad
\Sigma_{p_j}H_j'\longrightarrow\Lambda',
\]
with noncollapsing convergence of the respective ambient spaces.
In particular, by the relative stability theorem, $\Lambda'$ is an extremal homology sphere.

If $k\ge3$, then for sufficiently large $j$ we have
\begin{align*}
&p_j\in E_k(F_j)\\
&\iff E_{k-1}(\Sigma_{p_j}F_j)\ne\emptyset\\
&\iff E_{k-1}(S(\Lambda'))\ne\emptyset
\tag*{(Assumption \ref{ass:ind}(2))}\\
&\iff E_{k-2}(\Lambda')\ne\emptyset
\tag*{(Lemma \ref{lem:susp})}\\
&\iff E_{k-2}(\Sigma_{p_j}H_j')\ne\emptyset
\tag*{(Assumption \ref{ass:ind}(2))}\\
&\iff p_j\in E_{k-1}(H_j').
\end{align*}

If $k=2$, then similarly we have
\begin{align*}
&p_j\in E_2(F_j)\\
&\iff E_1(\Sigma_{p_j}F_j)\ne\emptyset\\
&\iff E_1(S(\Lambda'))\ne\emptyset
\tag*{(Assumption \ref{ass:ind}(2))}\\
&\iff \Lambda'\text{ is not a sphere}
\tag*{(Lemma \ref{lem:susp})}\\
&\iff \Sigma_{p_j}H_j'\text{ is not a sphere}
\tag*{(relative stability)}\\
&\iff p_j\in E_1(H_j').
\end{align*}

If $k=1$, then we have
\begin{align*}
&p_j\in E_1(F_j)\\
&\iff S(\Lambda')\text{ is not a sphere}
\tag*{(relative stability)}\\
&\iff S(\Sigma_{p_j}H_j')\text{ is not a sphere}
\tag*{(relative stability)}\\
&\iff p_j\in E_0(H_j')
\tag*{\eqref{eq:susp}}.
\end{align*}

In each case we obtain a contradiction to the choice of $p_j$.
This proves the desired equality.

Finally, we apply Assumption \ref{ass:ind}(2) to the convergence in Lemma \ref{lem:convex}(1).
Note that $\Sigma'$ is regarded as an extremal subset of $\bar B_{C(\Sigma)}(o,1)$, but its spaces of directions coincide with those of $\Sigma'$ as a subset of $\Sigma$.
This proves the last assertion.
\end{proof}

We next derive the equality \eqref{eq:main} by applying Claim \ref{clm:convex} to blow-ups of a fixed pair.

\begin{clm}\label{clm:key}
Let $F$ be an extremal homology manifold in an Alexandrov space $X$.
The set $E_k(F)$ is closed in $X$, and for any $p\in E_k(F)$ we have
\[
\Sigma_pE_k(F)=E_{k-1}(\Sigma_pF).
\]
\end{clm}

\begin{proof}
We first prove the equality for any $p\in\overline{E_k(F)}$.
For any sequence $r_j\to0$ of positive numbers, we have $(r_j^{-1}X,r_j^{-1}F,p)\longrightarrow(T_pX,T_pF,o)$.
Consider the convex sections $H_j$ given by Lemma \ref{lem:convex} with any choice of $c_j\to-1$.
Applying the last assertion of Claim \ref{clm:convex}, we obtain
\[
E_k(F)\cap H_j\longrightarrow E_{k-1}(\Sigma_pF).
\]
In particular, we see that any point of $E_{k-1}(\Sigma_pF)$ is the limit of directions at $p$ toward points of $E_k(F)$ approaching $p$.
Thus
\[
E_{k-1}(\Sigma_pF)\subset\Sigma_pE_k(F).
\]

Conversely, let $\xi\in\Sigma_pE_k(F)$ and take a sequence $q_j\in E_k(F)\setminus\{p\}$ converging to $p$ with $(q_j)'_p\to\xi$.
Taking $r_j=d(p,q_j)$ and $c_j=h_j(q_j)$, we have $q_j\in H_j$ and $c_j\to-1$.
The above convergence implies that $\xi\in E_{k-1}(\Sigma_pF)$.
This proves the equality.

In particular, if $p$ is an accumulation point of $E_k(F)$, then $E_{k-1}(\Sigma_pF)\ne\emptyset$ and hence $p\in E_k(F)$.
Therefore $E_k(F)$ is closed.
\end{proof}

\begin{rem}\label{rem:isolated}
Claim \ref{clm:key} implies that $E_k(F)$ has no isolated points if $k\ge2$, and that any isolated point of $E_1(F)$ belongs to $E_0(F)$ by \eqref{eq:E1}.
\end{rem}

We now prove Theorem \ref{thm:mainrel} for $E_k$ under Assumption \ref{ass:ind}.

\begin{proof}[Proof of Theorem \ref{thm:mainrel}]

We prove the extremality of $E_k(F)$.
By Claim \ref{clm:key} and Assumption \ref{ass:ind}(1), for any $p\in E_k(F)$, $\Sigma_pE_k(F)$ is an extremal subset of $\Sigma_pX$.
Thus it remains to check the additional conditions in Lemma \ref{lem:ext}.

If $\Sigma_pE_k(F)=\emptyset$, then $k=1$ and $p\in E_0(F)$ by Remark \ref{rem:isolated}.
In this case $p$ itself is an extremal point of $X$ by Property \ref{item:2}.

If $\Sigma_p E_k(F)$ consists of a single point, then by Claim \ref{clm:key}, so does $E_{k-1}(\Sigma_pF)$.
Hence $k=1$ or $2$ by Assumption \ref{ass:ind}(1).
In either case, this point is the unique nonmanifold point of $\Sigma_pF$ (by Remark \ref{rem:isolated} if $k=2$).
We show that $\operatorname{diam}\Sigma_pX\le\pi/2$, using the same argument as in Step 1 of the proof of \cite[Theorem 4.1]{F:cs}.

Suppose that $\operatorname{diam}\Sigma_pX>\pi/2$.
As in the proof of Perelman's suspension theorem \cite[Theorem 4.5]{Per:alex}, the distance function from either endpoint of a diameter is regular except at the two endpoints (in particular, both endpoints belong to $\Sigma_pF$ by extremality).
By the relative fibration theorem \cite[Theorem 9.7]{K:stab}, $\Sigma_pF$ also has a suspension structure with the same poles.
Since its nonmanifold points are extremal points of $\Sigma_pX$, they can occur only at the poles.
However, the two poles have homeomorphic neighborhoods in $\Sigma_pF$, contradicting the uniqueness of its nonmanifold point.
Therefore $\operatorname{diam}\Sigma_pX\le\pi/2$.
This completes the proof of the extremality of $E_k(F)$.

Finally, the local dimension of an extremal subset at a point coincides with the dimension of its tangent cone \cite[Section 3]{F:reg}.
Hence, by Claim \ref{clm:key} and Assumption \ref{ass:ind}(1), the local dimension of $E_k(F)$ at each point is either $k-1$ or $k$.
This proves Theorem \ref{thm:mainrel} for $E_k$.
\end{proof}

We now prove Theorem \ref{thm:stabconv} for $E_k$ under Assumption \ref{ass:ind}.

\begin{proof}[Proof of Theorem \ref{thm:stabconv}]
Let $(X_j,F_j)\to(X,F)$ be a noncollapsing convergence of Alexandrov spaces with extremal homology manifolds.

We first show that any $p\in E_k(F)$ can be approximated by points of $E_k(F_j)$.
By definition and \eqref{eq:E1}, we have $E_{k-1}(\Sigma_pF)\ne\emptyset$ unless $k=1$ and $p\in E_0(F)$.
In the latter case, the desired approximation follows from the relative stability theorem.
Thus we may assume that $E_{k-1}(\Sigma_pF)\ne\emptyset$.

Take an arbitrary sequence of points $p_j$ converging to $p$.
By choosing positive numbers $r_j\to0$ sufficiently slowly (cf.\ \cite[Lemma 4.1]{K:reg}), we obtain a noncollapsing convergence
\[
(r_j^{-1}X_j,r_j^{-1}F_j,p_j)\longrightarrow(T_pX,T_pF,o).
\]
For simplicity, we retain the notation $X_j$ and $F_j$ for the rescaled spaces.
Consider the convex sections $H_j$ given by Lemma \ref{lem:convex}.
By the last assertion of Claim \ref{clm:convex}, we have
\[
E_k(F_j)\cap H_j\longrightarrow E_{k-1}(\Sigma_pF)\ne\emptyset.
\]
Hence, after returning to the original scale, we obtain points of $E_k(F_j)$ converging to $p$.

Conversely, suppose that $p_j\in E_k(F_j)$ converge to $p\in F$.
We may assume that $p_j$ is not an isolated point of $E_k(F_j)$ for any $j$.
Indeed, if this fails for infinitely many $j$, then by Remark \ref{rem:isolated}, we have $k=1$ and $p_j\in E_0(F_j)$ for those $j$.
The relative stability theorem then gives $p\in E_0(F)$, and hence $p\in E_1(F)$ by \eqref{eq:E1}, as required.

Suppose now that $p_j$ is not isolated in $E_k(F_j)$.
It suffices to show that $E_{k-1}(\Sigma_pF)\ne\emptyset$.
To this end, we seek convex sections meeting $E_k(F_j)$ so that we can apply the last assertion of Claim \ref{clm:convex}.

As in the first part of the proof, we rescale the pairs $(X_j,F_j)$ sufficiently slowly at $p_j$ to obtain the limit pair $(T_pX,T_pF)$.
We first take auxiliary convex sections $H_j$ as in Lemma \ref{lem:convex} and consider the corresponding superlevel sets $H_j^+$.
Set
\[
G_j=E_k(F_j)\cap H_j^+.
\]
By Theorem \ref{thm:mainrel}, which we have already proved for $k$, and the proof of Lemma \ref{lem:convex}, $G_j$ is an extremal subset of $H_j^+$.
After passing to a subsequence, we may assume that $G_j$ converges to an extremal subset $G$ of $\bar B_{T_pX}(o,1)$ containing $o$.
See Figure \ref{fig:stability}.

\begin{figure}[ht]
\centering
\begin{tikzpicture}[line cap=round,line join=round,every node/.style={font=\normalsize,inner sep=2pt},
  boundary/.style={semithick},guide/.style={thin,dashed,gray},newsection/.style={semithick,dashed},
  sing/.style={line width=1.4pt},conv/.style={->,>=stealth,semithick}]
  \def\R{2.0}
  \def\D{7.3}
  \def\s{0.63}
  \def\a{25}
  \pgfmathdeclarefunction{radial}{1}{\pgfmathparse{\R*(1+.055*cos(2*#1)+.045*sin(#1))}}
  \coordinate (p) at (0,0);
  \coordinate (q) at (\a:{\s*radial(\a)});
  \coordinate (g) at (\a:{radial(\a)});
  \draw[boundary] plot[domain=0:360,samples=121,smooth cycle,variable=\t]
    ({radial(\t)*cos(\t)},{radial(\t)*sin(\t)});
  \draw[newsection] plot[domain=0:360,samples=121,smooth cycle,variable=\t]
    ({\s*radial(\t)*cos(\t)},{\s*radial(\t)*sin(\t)});
  \draw[sing] (p) .. controls ($(p)+(.32,.08)$) and ($(q)+(-.32,-.26)$) .. (q)
      .. controls ($(q)+(.29,.23)$) and ($(g)+(-.26,-.04)$) .. (g);
  \fill (p) circle[radius=1.35pt] node[below] {$p_j$};
  \fill (q) circle[radius=1.75pt] node[above right,inner sep=2pt,yshift=6pt] {$q_j$};
  \node[above left] at (138:{radial(138)}) {$H_j$};
  \node at (-.64,1.54) {$H_j^+$};
  \node[right] at ($(g)+(.02,.16)$) {$G_j$};
  \node[above] at (0,2.17) {$X_j$};
  \begin{scope}[xshift=\D cm]
    \coordinate (o) at (0,0);
    \coordinate (q0) at (\a:{\s*\R});
    \coordinate (g0) at (\a:\R);
    \draw[boundary] (o) circle[radius=\R cm];
    \draw[newsection] (o) circle[radius={\s*\R}];
    \draw[sing] (o)--(g0);
    \fill (o) circle[radius=1.35pt] node[below] {$o$};
    \fill (q0) circle[radius=1.75pt] node[above right,inner sep=2pt,yshift=6pt] {$q$};
    \node[right] at ($(g0)+(.02,.16)$) {$G$};
    \node at (0,1.60) {$\bar B_{T_pX}(o,1)$};
    \node[above] at (0,2.17) {$T_pX$};
  \end{scope}
  \draw[conv] (2.68,-.07)--({\D-2.68},-.07) node[midway,above] {$j\to\infty$};
\end{tikzpicture}
\caption{}
\label{fig:stability}
\end{figure}

If $G=\{o\}$, then by the relative stability theorem, $G_j$ consists of a single point for sufficiently large $j$.
This contradicts our assumption that $p_j$ is not an isolated point of $E_k(F_j)$.
Thus we can take $q\in G\setminus\{o\}$ and points $q_j\in G_j$ converging to $q$.
We now consider new convex sections $\widetilde H_j$ through $q_j$, rescaling the pairs $(X_j,F_j)$ by the factor $d(o,q)^{-1}$ so that Lemma \ref{lem:convex} applies.
By the last assertion of Claim \ref{clm:convex}, we have
\[
E_k(F_j)\cap\widetilde H_j\longrightarrow E_{k-1}(\Sigma_pF).
\]
Since $q_j\in E_k(F_j)\cap\widetilde H_j$, the limit set $E_{k-1}(\Sigma_pF)$ is nonempty.
Hence $p\in E_k(F)$.

This completes the proof of Theorem \ref{thm:stabconv} for $E_k$ and thus the induction.
\end{proof}

Theorem \ref{thm:main'} is the special case $F=X$ of Theorem \ref{thm:mainrel}, and Theorem \ref{thm:main} immediately follows from Theorem \ref{thm:main'}.
It remains to prove Corollary \ref{cor:main} and Theorem \ref{thm:ext}.

\begin{proof}[Proof of Corollary \ref{cor:main}]
Suppose that $E_k(\Sigma)$ is nonempty.
By Theorem \ref{thm:main'}, it is an extremal subset of dimension at most $k$.
If its dimension is positive, the conclusion follows from \cite[Lemma 4.7]{F:cs}.
If its dimension is zero, it consists of extremal points, which contradicts the existence of three points with pairwise distance $>\pi/2$ (see \cite[Remark 4.10]{F:cs}).
\end{proof}

\begin{proof}[Proof of Theorem \ref{thm:ext}]
Let $F$ be a primitive extremal subset of $X$ and set $E=F\setminus\mathring F$.
Recall that $E$ is an extremal subset of dimension less than $\dim F$.

Since $\mathring F$ is a topological manifold, we can define $E_k(\mathring F)$ in the same way as before, using the iterated spaces of directions of $F$ at points of $\mathring F$.
Although $\mathring F$ need not be an extremal subset of $X$, the proof of Theorem \ref{thm:mainrel} is local with respect to the homology manifold assumption.
More precisely, the homology manifold assumption in Claim \ref{clm:convex} is only needed near the convex sections.
In the proof of Claim \ref{clm:key}, these sections are constructed by blowing up at the given point.
If the point belongs to $\mathring F$, the sections lie in $X\setminus E$ for sufficiently large $j$.
Thus the same equality as in Claim \ref{clm:key} holds at points of $\mathring F$.

Thus $E_k(\mathring F)$ is closed in $X\setminus E$, has dimension at most $k$, and satisfies the conditions of Lemma \ref{lem:ext} at each of its points.
Since $E$ is extremal, it follows that $E\cup E_k(\mathring F)$ is an extremal subset of $X$.
Recall that by Property \ref{item:3}, we may assume $k\le\dim F-3$.
Hence $E\cup E_k(\mathring F)$ is properly contained in $F$.
By the definition of the main part, this implies that $E_k(\mathring F)=\emptyset$, completing the proof.
\end{proof}

\appendix

\section{Infinitesimal stability theorem}\label{sec:stab}

In this appendix, we prove Theorem \ref{thm:stab}.
We first extend \cite[Lemma 5.2]{K:reg} by Kapovitch to extremal subsets, allowing Alexandrov spaces with boundary.

\begin{lem}\label{lem:level}
Let $F$ be an extremal subset of an Alexandrov space $X$ and let $h$ be a strictly concave function on an open subset of $X$ attaining its maximum at $p\in X$.
Let $c<h(p)$ be such that $\{h\ge c\}$ is compact and convex and meets $F$.
Then $p\in F$ and
\[
F\cap\{h=c\}\cong\Sigma_pF.
\]
\end{lem}

\begin{proof}
We follow Kapovitch's proof in \cite[Lemma 5.2]{K:reg}, using the relative stability theorem in place of the usual stability theorem.
First, $p\in F$, since the gradient flow of $h$ preserves $F$ and converges to $p$.

As in the proof of Lemma \ref{lem:convex}, for $c\le t<h(p)$, the pairs
\[
(\{h\ge t\},F\cap\{h=t\})
\]
consist of compact Alexandrov spaces and their extremal subsets and vary continuously with $t$.
By the relative stability theorem (or by the relative fibration theorem), the homeomorphism type of the relative level sets is independent of $t$.

Suppose first that
\[
h(x)\le h(p)-Ld(p,x)
\]
near $p$ for some $L>0$.
Blowing up $h$ at $p$, we obtain a positively homogeneous concave function $d_ph$ on $T_pX$.
By the above inequality, this function is negative away from the vertex.
Thus its negative level sets in $T_pF$ are homeomorphic to $\Sigma_pF$ by radial projection.
On the other hand, as $t\to h(p)$, the relative level sets of $h$, together with the corresponding superlevel sets, converge after rescaling to those of $d_ph$ at level $-1$.
By the relative stability theorem, these relative level sets are homeomorphic.
Combining the two homeomorphisms, we obtain
\[
F\cap\{h=t\}
\cong T_pF\cap\{d_ph=-1\}
\cong\Sigma_pF.
\]
Together with the preceding paragraph, this proves the assertion.

In the general case, as in Kapovitch's proof, we add to $h$ a small multiple of an auxiliary strictly concave function $g$ attaining its maximum at $p$ and satisfying the above inequality.
The construction of such a function works also for Alexandrov spaces with boundary, as in the proof of Lemma \ref{lem:conc}.
By the preceding argument, the relative level sets of $h+\varepsilon g$ sufficiently close to its maximum are homeomorphic to $\Sigma_pF$ for $\varepsilon>0$.
As $\varepsilon\to0$, the relative level sets of $h+\varepsilon g$ converge to those of $h$, together with the corresponding superlevel sets.
The desired conclusion then follows from the relative stability theorem.
\end{proof}

We now combine Lemmas \ref{lem:convex} and \ref{lem:level} to prove Theorem \ref{thm:stab}.

\begin{proof}[Proof of Theorem \ref{thm:stab}]
By a contradiction argument, it suffices to prove the assertion along a further subsequence of any given subsequence.
For $k\ge1$, we prove the following strengthening of the theorem.

\begin{clm}\label{clm:stab}
The points $\hat p_j$ in the conclusion of Theorem \ref{thm:stab} can be chosen so that, after passing to a subsequence, we have a noncollapsing convergence
\begin{equation}\label{eq:stablink}
(\Sigma_{\hat p_j}X_j,\Sigma_{\hat p_j}F_j)\longrightarrow(\Lambda,\Lambda')
\end{equation}
and some $(k-1)$-th iterated space of directions of $\Lambda'$ is homeomorphic to the given $\Sigma_p^kF$.
Here we regard a space itself as its zeroth iterated space of directions.
\end{clm}

The proof proceeds by induction on $k$ according to the following scheme:
\[
\begin{aligned}
\text{Claim }(k-1)
&\Longrightarrow\text{Claim }(k)
&& (k\ge2),\\
\text{Claim }(k)+\text{Theorem }(k-1)
&\Longrightarrow\text{Theorem }(k)
&& (k\ge1).
\end{aligned}
\]
We first explain the second implication, regarding the relative stability theorem as the case $k=0$ of Theorem \ref{thm:stab}.
Once the points $\hat p_j$ are chosen as in the claim, applying the theorem for $k-1$ to \eqref{eq:stablink} yields
\[
\Sigma^{k-1}(\Sigma_{\hat p_j}F_j)
\cong\Sigma^{k-1}\Lambda'
\cong\Sigma_p^kF
\]
for sufficiently large $j$, as desired.
Thus it remains to prove the claim by induction on $k$.

\begin{proof}[Proof of Claim \ref{clm:stab}]
In both the base case and the induction step, we use the convex sections given by Lemma \ref{lem:convex}.
We first describe their construction in the present setting.
Let $(X_j,p_j)\to(X,p)$ and $F_j\to F$ be as in Theorem \ref{thm:stab}.
By choosing positive numbers $r_j\to0$ sufficiently slowly (cf.\ \cite[Lemma 4.1]{K:reg}), we obtain a noncollapsing convergence
\[
(r_j^{-1}X_j,r_j^{-1}F_j,p_j)\longrightarrow(T_pX,T_pF,o).
\]
Hereafter, we retain the notation $X_j,F_j$ for the rescaled spaces.
Let $h_j$, $H_j^+$ and $H_j'$ be as in Lemma \ref{lem:convex}.
By (1) of the lemma, we have
\begin{equation}\label{eq:stabsection}
(H_j^+,H_j')\longrightarrow(\bar B_{T_pX}(o,1),\Sigma_pF).
\end{equation}

\step{Step 1}
We first prove the case $k=1$.
By the relative stability theorem applied to \eqref{eq:stabsection}, $H_j'$ is homeomorphic to $\Sigma_pF$ for sufficiently large $j$.
Let $\hat p_j$ be the maximum point of $h_j$.
Applying Lemma \ref{lem:level}, we obtain $\hat p_j\in F_j$ and
\[
\Sigma_{\hat p_j}F_j\cong H_j'\cong\Sigma_pF.
\]
Passing to a subsequence, we obtain the convergence \eqref{eq:stablink}.
By the relative stability theorem, we have
\[
\Lambda'\cong\Sigma_{\hat p_j}F_j\cong\Sigma_pF
\]
for sufficiently large $j$.
This proves the claim for $k=1$.

\step{Step 2}
Suppose now that $k\ge2$ and the claim holds for $k-1$.

Let $\Sigma'=\Sigma_p^kF$ be the given $k$-th iterated space of directions.
By definition, $\Sigma'$ is a $(k-1)$-th iterated space of directions of $\Sigma_pF$ at some $\xi\in\Sigma_pF$.
Applying the claim for $k-1$ to \eqref{eq:stabsection} at $\xi$, we obtain points $\hat p_j\in H_j'$ converging to $\xi$ and, after passing to a subsequence, a noncollapsing convergence
\[
(\Sigma_{\hat p_j}H_j^+,\Sigma_{\hat p_j}H_j')\longrightarrow(\widetilde\Lambda,\widetilde\Lambda')
\]
such that some $(k-2)$-th iterated space of directions of $\widetilde\Lambda'$ is homeomorphic to $\Sigma'$.

We now consider the spaces of directions of the original pair $(X_j,F_j)$ at the same points $\hat p_j\in H_j'\subset F_j$.
After passing to a further subsequence, we obtain the noncollapsing convergence \eqref{eq:stablink}.
By Lemma \ref{lem:convex}(2), the two limits are related by the isometry
\[
\Lambda'=S(\widetilde\Lambda').
\]
Since $\widetilde\Lambda'$ is the space of directions of $\Lambda'$ at either pole, some $(k-1)$-th iterated space of directions of $\Lambda'$ is homeomorphic to $\Sigma'=\Sigma_p^kF$.
This proves the claim for $k$ and completes the induction.
\end{proof}

This completes the proof of Theorem \ref{thm:stab}.
\end{proof}

\end{document}